\documentclass[12pt]{amsart}
\usepackage{amsfonts}
\usepackage{amsmath}
\usepackage{amssymb}
\usepackage{centernot}
\usepackage[margin=1.2in]{geometry}
\usepackage{xcolor}
\usepackage{hyperref}

\newtheorem{theorem}{Theorem}[section]

\newtheorem{lemma}[theorem]{Lemma}

\theoremstyle{definition}

\numberwithin{equation}{section}

\begin{document}

\title[PNT $\centernot\Longrightarrow M(x)=o(x)$ for Beurling primes]{The PNT does not imply $ M(x)=o(x)$ for Beurling  primes}

\author[J.~Vindas]{Jasson Vindas}
\thanks{This work was supported by Ghent University through the grant BOFBAF4y202401155} 
\address{Department of Mathematics: Analysis, Logic and Discrete Mathematics\\ Ghent University\\
  Krijgslaan 281\\ B 9000 Ghent\\ Belgium} 
\email{jasson.vindas@UGent.be}


\begin{abstract} In classical analytic number theory, the prime number theorem (PNT) is equivalent to the bound $M(x)=o(x)$ for the sum function of the M\"{o}bius function. We prove that $M(x)=o(x)$ is not an unconditional consequence of the PNT for Beurling primes. In fact, we construct a Beurling generalized number system satisfying the PNT but for which
$$
\limsup_{x\to\infty}\left|\frac{M(x)}{x}\right|=\infty.
$$
\end{abstract}

\maketitle

\section{Introduction}  \label{Sec Intro}
There are several asymptotic relations in classical prime number theory that are considered to be equivalent to the PNT. This means that they are deducible from one another by quite simple real variable arguments (cf. \cite{diamond82,landau}). In the past fifteen years, the analogs of these ``PNT equivalences''  have been thoroughly investigated for Beurling
generalized numbers; see \cite{d-d-v,d-vPNTequiv2017,diamond2023,d-z2012,d-z2017} and \cite[Chapter 14]{diamond-zhangbook}. It has been discovered that various of the different implications may fail without extra hypotheses, and conditions have also been
determined under which the implications do or do not hold in the Beurling context.

One relation that has not yet been fully understood is the implication
\begin{equation}
\label{PNTimpliesMeq}
\mbox{PNT}\implies M(x)=o(x),
\end{equation}
with $M(x)$ being the sum function of the M\"{o}bius function. The common belief appears to be that $M(x)=o(x)$ is not an unconditional consequence of the PNT for Beurling primes (cf. \cite{d-d-v,d-z2017,V24}), but, to the best of our knowledge, no proof of such a statement has been given so far.

The goal of this article is to settle this question and show that the PNT does not necessarily imply $M(x)=o(x)$. In fact, we prove that it does not even ensure the bound
$M(x)=O(x)$.

\begin{theorem}\label{PNTMth1}
There is a  Beurling generalized number system satisfying the PNT
\begin{equation*}
\pi(x)\sim \frac{x}{\log x}, \qquad x\to\infty,
\end{equation*}
but for which
\begin{equation}
\label{PNTMeq3}
\limsup_{x\to\infty}\frac{|M(x)|}{x}=\infty.
\end{equation}
\end{theorem}

We establish Theorem \ref{PNTMth1} by an explicit construction of an example satisfying all of its requirements. The ideas underlying our construction are sketched and motivated in Sections \ref{Sec 2 PNTM} and \ref{Concluding remarks}, while the technical details are presented in Sections \ref{Sec 3 PNTM} and \ref{Sec 4 PNTM}. We refer to \cite{b-d69,beurling1937,diamond-zhangbook,k75,m-v2007} for general accounts on the theory of generalized numbers; in particular, our notation follows the conventions from \cite{diamond-zhangbook}.

\section{Setup and preliminaries}\label{Sec 2 PNTM}

Our strategy for proving Theorem \ref{PNTMth1} will first be to exhibit a continuous analog of a generalized number system \cite{beurling1937,diamond-zhangbook}, that is, a pair of non-decreasing right-continuous functions $N(x)$ and $\Pi(x)$  with $N(1)=1$ and $\Pi(1)=0$, both being supported on $[1,\infty)$ and linked by the Beurling zeta function relation
\begin{equation}
\label{PNTMeq2.1}
\zeta(s):=\exp\left(\int_{1^{-}}^{\infty} x^{-s}\mathrm{d}\Pi(x)\right)=\int_{1^{-}}^{\infty} x^{-s}\mathrm{d}N(x),
\end{equation}
such that
\begin{equation}
\label{PNTMeq2.2}
\Pi(x)\sim \frac{x}{\log x}
\end{equation}
and
\begin{equation}
\label{PNTMeq2.3}
\sup_{1<\Re e\: s<2}\left|\frac{\Re e\: s-1}{s\zeta(s)}\right|=\infty.
\end{equation}
Since the Mellin transform of the measure $\mathrm{d}M$, the multiplicative convolution inverse \cite{diamond-zhangbook} of $\mathrm{d}N$, satisfies
\[
\frac{1}{\zeta(s)}=\int_{1^{-}}^{\infty} x^{-s}\mathrm{d}M(x),
\]
and the bound $M(x)=O(x)$ would force the expression in \eqref{PNTMeq2.3} to be finite,
$$
\left|\frac{1}{s\zeta(s)}\right|
=\left|\int_1^\infty \frac{M(x)}{x^{s+1}}\,\mathrm{d}x\right|
\ll\frac{1}{\Re e\: s-1},
$$
we obtain at once that \eqref{PNTMeq3} follows from  \eqref{PNTMeq2.3}.

Our continuous Riemann generalized prime distribution function $\Pi(x)$ will arise as a suitable perturbation of $\mathrm{Li}(x)$,
\begin{equation}
\label{PNTMeq2.5}
\Pi(x)=\mathrm{Li}(x)+R(x),
\end{equation}
where $\mathrm{Li}(x)$ stands for the normalized logarithmic integral
$$
\mathrm{Li}(x)=\int_{1}^{x}\frac{1-1/u}{\log u}\,\mathrm{d}u,\qquad x\geq 1.
$$
The construction of $R(x)$ will be carried out in Section \ref{Sec 3 PNTM}. 

In Section~\ref{Sec 4 PNTM} we verify that $\Pi$ and its zeta function satisfy \eqref{PNTMeq2.2} and \eqref{PNTMeq2.3}, respectively. We will then proceed to select a discrete Beurling generalized prime number system $1<p_1\leq\cdots\leq p_k\leq\cdots$ whose generalized prime counting function 
\begin{equation}
\label{PNTMeq2.6}
\pi_D(x)=\sum_{p_k\leq x}1
\end{equation}
lies sufficiently close to $\Pi(x)$ so that $\pi_{D}(x)$ satisfies the PNT  and \eqref{PNTMeq3} holds for the sum function of its M\"{o}bius function
\[
M_D(x)=\sum_{n_k\leq x}\mu(n_k),
\]
with $1=n_0\leq n_1\leq n_2\leq\cdots\leq n_k\leq\cdots$ being its associated system of Beurling generalized integers.

In preparation for the next sections, let us point out \cite{diamond-zhangbook} that the continuous generalized integer distribution function corresponding to $\mathrm{Li}(x)$ is
$$
N_0(x)=x,\qquad x\geq 1.
$$
In fact,
\begin{equation}
\label{PNTMeq2.8}
\zeta_0(s):=\frac{s}{s-1}=\int_{1^{-}}^{\infty} x^{-s}\mathrm{d}N_0(x)=\exp\left(\int_{1}^{\infty} x^{-s}\mathrm{d}\mathrm{Li}(x)\right).
\end{equation}
Furthermore, we will  make use of the following simple lemma, whose proof is left to the reader.

\begin{lemma}
\label{PNTMl2.1} Let $T\in L^{1}_{loc}(\mathbb{R})$ be $2\pi$-periodic with mean
$$
m_T=\frac{1}{2\pi}\int_{0}^{2\pi} T(u)\:\mathrm{d}u.
$$
If $\rho$ is absolutely continuous and monotone on $[a,b]$, then

$$
\int_{a}^{b}T(nu)\rho(u)\mathrm{d}u= m_{T}\int_{a}^{b}\rho(u)\mathrm{d}u + O\left(\frac{(|\rho(a)|+|\rho(b)|)}{n} \|T\|_{L^1[0,2\pi]}  \right).
$$

\end{lemma}

Let $F_n$ be the Fej\'{e}r kernel
$$
F_n(u)
=1+ 2\sum_{k=1}^{n-1}\left(1-\frac{k}{n}\right)\cos(ku)=\frac{1}{n}\left(\frac{\sin(nu/2)}{\sin(u/2)}\right)^{2},\qquad n\in\mathbb{N}.
$$
 We consider the sequence of trigonometric polynomials 
\begin{equation}
\label{PNTMeqTrigo}
T_n(u)=\left(1+\frac{2}{n}\right)F_{n}(u-\pi)-1=\frac{2}{n} -2\left(1+\frac{2}{n}\right)\left(1-\frac{1}{n}\right) \cos u+ \dots .
\end{equation}
The relevance of $T_n$ to our analysis lies in the following four properties:

\begin{equation}
\label{PNTMeq2.9}
1+T_{n}(u)\geq 0,
\end{equation}
\begin{equation}
\label{PNTMeq2.10}
\frac{1}{2\pi}\int_{0}^{2\pi} T_{n}(u)\:\mathrm{d}u=\frac{2}{n},
\end{equation}
\begin{equation}
\label{PNTMeq2.11}
c_n:=-\frac{1}{2\pi}\int_{0}^{2\pi} T_{n}(u)\cos u\:\mathrm{d}u= 1+\frac{1}{n}-\frac{2}{n^2} ,
\end{equation}
and
\begin{equation}
\label{PNTMeq2.12}
\frac{1}{2\pi}\int_0^{2\pi}|T_n(u)|\,\mathrm{d}u\leq 3.
\end{equation}

Using \eqref{PNTMeq2.10}, \eqref{PNTMeq2.11}, and \eqref{PNTMeq2.12} and specializing Lemma \ref{PNTMl2.1} to the functions
$$
T(u)= T_n(u),\: -T_{n}(u)\cos u,\: |T_n(u)|,
$$
 we immediately obtain:

\begin{lemma}\label{PNTMl2.2} 
Let $\rho$ be absolutely continuous, non-negative, and monotone on $[a,b]$, then
$$
\int_{a}^{b}T_n(nu)\rho(u)\mathrm{d}u= \frac{2}{n}\int_{a}^{b}\rho(u)\mathrm{d}u + O\left(\frac{\rho(a)+\rho(b)}{n} \right),
$$
$$
-\int_{a}^{b}T_n(nu)\cos(nu)\rho(u)\mathrm{d}u= c_n \int_{a}^{b}\rho(u)\mathrm{d}u + O\left(\frac{\rho(a)+\rho(b)}{n} \right),
$$
and
$$
\int_a^b |T_n(nu)|\rho(u)\,\mathrm{d}u
\leq 3\int_a^b\rho(u)\,\mathrm{d}u
+O\left(\frac{\rho(a)+\rho(b)}{n}\right).
$$
\end{lemma}
 
\section{The perturbation}\label{Sec 3 PNTM}

This section is devoted to constructing the perturbation function $R(x)$ that shall occur in \eqref{PNTMeq2.5} for our example. Our definition of $R$ depends upon a suitable unbounded sparse sequence 
\[e=a_1<a_2<a_3\cdots<a_n<\cdots\]
to be selected recursively below. We require that  $a_{n}^{2}\leq a_{n+1}$.

We define 
\begin{equation}
\label{PNTMeq3.1}
R(x)=\begin{cases}
R(a_n)+\displaystyle\int_{a_n}^x T_n(n\log u)\,\mathrm{d}\mathrm{Li}(u) & \mbox{if } x\in[a_n,a_{n+1}],\\
0 & \mbox{if } x\leq e,
\end{cases}
\end{equation}
with the trigonometric polynomials $T_n$ given by \eqref{PNTMeqTrigo}.

We first show that
\begin{equation}
\label{PNTMeq3.2}
R(x)=o\left(\frac{x}{\log x}\right).
\end{equation}
Indeed, let $x\in [a_n,a_{n+1}]$ with $n\geq2$. Applying Lemma \ref{PNTMl2.2} with $\rho(u)=1/u$,
$$
\int_{\log a_n}^{\log x}T_n(nu)\frac{\mathrm{d}u}{u}
=\frac{2}{n}\log\frac{\log x}{\log a_n}
+O\left(\frac{1}{n\log a_n}\right)\ll\frac{x}{n\log x}.
$$
Another application of the same lemma with now
 $\rho(u)=e^u/u$ thus yields
\begin{align*}
R(x)-R(a_n)&=\int_{\log a_n}^{\log x} T_n(nu)\frac{e^u}{u}\,\mathrm{d}u
+O\left(\frac{x}{n\log x}\right)
\\
&=\frac{2}{n}\int_{\log a_n}^{\log x}\frac{e^u}{u}\,\mathrm{d}u
+O\left(\frac{x}{n \log x}\right)\ll\frac{x}{n\log x}.
\end{align*}
Using this very last inequality in a recursive fashion and noticing the geometric increase $2 a_k/\log a_k\leq a_{k+1}/\log a_{k+1}$, we see that 
\[
R(a_n)\ll\sum_{k=2}^{n}\frac{a_{k}}{k\log a_{k}}
\leq \frac{a_n}{\log a_n}\sum_{k=0}^{n-2}\frac{1}{(n-j)2^{j}}=
o\left(\frac{a_n}{\log a_n}\right).
\]
 This yields \eqref{PNTMeq3.2}.

We now claim that we may choose the sequence $\{a_n\}_{n=1}^{\infty}$ in such a way that
\begin{equation}
\label{PNTMeq3.3}
-\int_e^\infty x^{-\sigma_n}\cos(n\log x)\frac{\mathrm{d}R(x)}{x}
\geq \log\frac{1}{\sigma_n}+n^2, \qquad n\geq 4,
\end{equation}
where
$$
\sigma_n=\frac{1}{\log a_{n+1}}.
$$
The remainder of this section is devoted to proving that such a choice is possible. 

We apply the last estimate in Lemma \ref{PNTMl2.2} on each interval
$[\log a_k,\log a_{k+1}]$, with $\rho(u)=1/u$ for $k<n$ and
$\rho(u)=e^{-\sigma_n u}/u$ for $k>n$, so that we obtain
\begin{align*}
-\int_e^\infty x^{-\sigma_n}&\cos(n\log x)\frac{\mathrm{d}R(x)}{x}
\\
&
\geq -3\int_{e}^{a_n} \frac{\mathrm{d}x}{x\log x}   -\int_{a_n}^{a_{n+1}} T_n(n \log x )\cos(n\log x)\frac{\mathrm{d}x}{x^{1+\sigma_n}\log x }\\
&\qquad   - 3\int_{a_{n+1}} ^{\infty}\frac{\mathrm{d}x}{x^{1+\sigma_n}\log x } 
+O(1)\\
 &
 \geq -3\log \log a_n  -\int_{\log a_n}^{\log a_{n+1}} T_n(n u )\cos(n u)\frac{e^{-\sigma_{n}u}}{u }\:\mathrm{d}u +O(1),
 \end{align*}
To estimate the contribution of the above integral on the main interval $[\log a_n,\log a_{n+1}]$, we employ the second asymptotic formula from Lemma \ref{PNTMl2.2} with $\rho(u)=e^{-\sigma_n u}/u$, so that
\begin{align*}
-\int_{\log a_n}^{\log a_{n+1}} T_n(n u )\cos(n u)\frac{e^{-\sigma_{n}u}}{u }\:\mathrm{d}u &=c_n\int_{\log a_n}^{\log a_{n+1}}\frac{e^{-\sigma_{n}u}}{u }\:\mathrm{d}u +o(1)\\
&=c_n\int_{\log a_n}^{\log a_{n+1}}\frac{\mathrm{d}u}{u } +O(1)\\
&
=c_n\log\log a_{n+1}-c_n\log\log a_n+O(1).
\end{align*}
As 
 $1+1/(2n)\leq c_n\leq 5/4$ for $n\geq 4$, we conclude that
\begin{align*}
-\int_e^\infty x^{-\sigma_n}\cos(n\log x)\frac{\mathrm{d}R(x)}{x}
&\geq\left(1+\frac{1}{2n}\right)\log \log a_{n+1}-5\log \log a_n-C
\\
&
= \log \frac{1}{\sigma_n} +\frac{\log \log a_{n+1}}{2n}-5\log \log a_n-C
\end{align*}
for some absolute constant $C$.

To achieve \eqref{PNTMeq3.3}, it therefore suffices to choose $a_{n+1}$ recursively so that both 
$$
\log a_{n+1}\geq 2\log a_n\qquad \mbox{and}\qquad
\frac{\log \log a_{n+1}}{2n}\geq 5\log \log a_n+C+n^2
$$
hold for $n\geq 4$.
\section{The example: proof of Theorem \ref{PNTMth1}}\label{Sec 4 PNTM}

As anticipated, we define $\Pi$ via \eqref{PNTMeq2.5} with $R$ given as in Section \ref{Sec 3 PNTM}, see \eqref{PNTMeq3.1}. This continuous Riemann generalized prime distribution function is non-decreasing because (cf. \eqref{PNTMeq2.9})
$$
\mathrm{d}\Pi(x)=\left(1+T_{n}(n\log x)\right)\mathrm{d}\mathrm{Li}(x) \qquad \mbox{on }[a_n,a_{n+1}].
$$
 In view of \eqref{PNTMeq3.2}, the function $\Pi$ satisfies the PNT in the form \eqref{PNTMeq2.2}.

It remains to check that the corresponding zeta function \eqref{PNTMeq2.1} fulfills \eqref{PNTMeq2.3}. Employing \eqref{PNTMeq2.8}, 
$$
\zeta(s)=\frac{s}{s-1}\exp\left(\int_e^\infty x^{-s}\mathrm{d}R(x)\right), \qquad \mbox{for } \Re e\: s>1.
$$
Picking now
$$
s_n=1+\sigma_n+i n,\qquad \sigma_n=\frac{1}{\log a_{n+1}},
$$
we derive from \eqref{PNTMeq3.3} that
\begin{equation}
\label{PNTMeq4.1}
\begin{split}
\left|\frac{\Re e\: s_n-1}{s_n\zeta(s_n)}\right|
&=\frac{\sigma_n|s_n-1|}{|s_n|^2}
\exp\left(-\int_e^{\infty}x^{-\sigma_n}\cos(n\log x)\frac{\mathrm{d}R(x)}{x}\right)
\\
&\gg\frac{\sigma_n}{n}\exp\left(-\log \sigma_n+n^2\right)
=\frac{e^{n^2}}{n}, \qquad n\to\infty.
\end{split}
\end{equation}
This establishes \eqref{PNTMeq2.3} for the continuous Beurling system.

The function $\Pi$ is continuous and increasing on $[1,\infty)$. We may thus define the sequence of Beurling generalized primes
$$
1<p_k=\Pi^{-1}(k),\qquad k\in\mathbb{N}.
$$
Observe that
$$
\pi_D(x)=\sum_{p_k\leq x}1=\lfloor\Pi(x)\rfloor=\Pi(x)+O(1),
$$
and thus the PNT holds for this generalized number system by \eqref{PNTMeq2.2}.

Next, consider the Riemann generalized prime counting function
$$
\Pi_D(x)=\sum_{j=1}^{\infty}\frac{\pi_D(x^{1/j})}{j}=\Pi(x)+E(x)
$$
with $E(x)=O(\sqrt{x})$. We have, for $\Re e\: s\geq 1$,
\begin{equation}
\label{PNTMeq4.2}
\int_1^{\infty}x^{-s}\mathrm{d}E(x)
=s\int_1^{\infty}\frac{E(x)}{x^{s+1}}\,\mathrm{d}x
\ll |s|\int_1^{\infty}\frac{\mathrm{d}x}{x^{3/2}}\ll |s|.
\end{equation}

The zeta function of our discrete generalized number system can be expressed as
$$
\zeta_D(s)=\prod_{k=1}^{\infty}\left(1-\frac{1}{p_k^s}\right)^{-1}=\exp\left(\int_1^{\infty}x^{-s}\mathrm{d}\Pi_{D}(x)\right)
=\zeta(s)\exp\left(\int_1^{\infty}x^{-s}\mathrm{d}E(x)\right).
$$
Picking again $s_n=1+\sigma_n+in$, we deduce from \eqref{PNTMeq4.1} and \eqref{PNTMeq4.2} that 
\[
\left|\frac{\Re e\: s_n-1}{s_n\zeta_D(s_n)}\right|= e^{O(n)}\left|\frac{\Re e\: s_n-1}{s_n\zeta(s_n)}\right|
=\exp(n^2+O(n))\to\infty.
\]
Consequently, arguing as in Section~\ref{Sec 2 PNTM} with $M_D$ and $\zeta_D$ instead of $M$ and $\zeta$, we infer that
$$
\limsup_{x\to\infty}\frac{|M_D(x)|}{x}=\infty,
$$
which completes the proof of Theorem~\ref{PNTMth1}.

\section{Concluding remarks}\label{Concluding remarks}

We end this article with some comments on the construction we have carried out in the previous sections. The guiding principle behind our considerations is essentially \cite[Theorem 1.1]{V24}, a result originally devised to refute a candidate example for disproving the implication \eqref{PNTimpliesMeq} that was proposed by Kahane in a personal communication during a visit of the author to Paris in the spring of 2017. 

A particular case of \cite[Theorem 1.1]{V24} states that if a Riemann prime distribution function $\Pi(x)$ is of the form $\Pi(x)=\operatorname*{Li}(x)+R(x)$  with remainder term 
\begin{equation}
\label{PNTMeq5.1}
R(x)=o\left(\frac{x}{\log x}\right),
\end{equation}
 then the additional condition
\begin{equation}
\label{PNTMeq5.2}
\int_{1^{-}}^{x} |\mathrm{d}R(u)|=o\left(\frac{x}{\log x}\right)
\end{equation}
always makes $M(x)$ satisfy
\begin{equation}
\label{PNTMeq5.3}
M(x)=o(x).
\end{equation}
Therefore, if one would like to break \eqref{PNTMeq5.3} under the PNT \eqref{PNTMeq5.1}, the measure $\mathrm{d}R(u)$ must necessarily display oscillatory behavior. 

Considering candidate examples of the form \eqref{PNTMeq3.1} with trigonometric polynomials $T_n$ fulfilling the positivity requirement \eqref{PNTMeq2.9} is thus quite natural. In fact, adding infinite arcs of trigonometric polynomials as perturbations has been a fruitful strategy when solving other problems in the area, see for instance \cite{b-d-v24}. The size of $|T_n|$ cannot be too small because otherwise \eqref{PNTMeq5.2} would prevent \eqref{PNTMeq5.3} from holding true. Hence, the way to achieve \eqref{PNTMeq5.1} is by rather asking the mean of $T_n$ to be small, while we still need to keep the size of $\|T_n\|_{\infty}$ away from 0 in order to have the possibility of violating \eqref{PNTMeq5.2}. The inspiration for incorporating the key condition \eqref{PNTMeq2.3} into our arguments comes from \cite[Example 4.2]{d-d-v}, while Lemma \ref{PNTMl2.1} is a version of a distributional asymptotic property of periodic distributions discussed in \cite[Theorem 3.7.4, p.~146]{e-k2002}. 
 Intuitively, to generate the desired excessive growth in the integrals occurring in \eqref{PNTMeq3.3} and so be able to defy \eqref{PNTMeq5.3}, we need to concentrate the mass of $T_n(u)$ near the minima of $\cos u$. This is precisely the role of the translated F\'{e}jer kernel $F_{n}(u-\pi)$, which motivates the specific choice of $T_n$ we made in \eqref{PNTMeqTrigo}. 

Observe that the PNT \eqref{PNTMeq5.1} implies
$$
\int_1^x|\mathrm{d}R(u)|=\int_1^x|\mathrm{d}(\Pi- \mathrm{Li})(u)| \leq \Pi(x)+\mathrm{Li}(x)\sim\frac{2x}{\log x}.
$$
Interestingly, the perturbation measure we constructed in Section \ref{Sec 3 PNTM} achieves extremal asymptotic growth for $\int_1^x|\mathrm{d}R(u)|$, namely,
$$
\int_1^x|\mathrm{d}R(u)|\sim\frac{2x}{\log x}.
$$
Indeed, one readily verifies that
$$
\frac{1}{2\pi}\int_{0}^{2\pi}|T_n(u)|\:\mathrm{d}u
=2+o(1).
$$
Thus, arguing as in the proof of \eqref{PNTMeq3.2} via Lemma \ref{PNTMl2.1}, we obtain
$$
\int_{a_n}^x|\mathrm{d}R(u)|=(2+o(1)) \big(\mathrm{Li}(x)-\mathrm{Li}(a_n)\big)
+O\left(\frac{x}{n\log x}\right),
$$
for $a_n\leq x\leq a_{n+1}$. The assertion follows upon summing over all the intervals, since $a_n/\log a_n$ increases at least geometrically.

Finally, although Theorem \ref{PNTMth1} shows that \eqref{PNTimpliesMeq} fails in general, there are several important sufficient conditions for $M(x)=o(x)$ that have been established in the literature. Besides \cite[Theorem 1.1]{V24} quoted above, one can show that if the PNT is augmented with the upper bound
$$
N(x)\ll x,
$$
one can then guarantee the validity of $M(x)=o(x)$, see \cite[Theorem 2.1]{d-d-v}. Moreover, \cite[Corollary 1.2]{d-m-v} states that $M(x)=o(x)$ also holds true if the generalized integer counting function admits a positive asymptotic density, that is, $N(x)\sim a x$ for some $a>0$, and $\pi$ satisfies the Chebyshev upper bound $\pi(x)\ll x/\log x$.

\end{document}